\documentclass[12pt,a4paper,reqno]{amsart}
\usepackage[utf8]{inputenc}
\usepackage[english]{babel}
\usepackage{amsmath,amssymb,amsthm}
\usepackage{mathtools}
\usepackage{mathrsfs}
\usepackage{relsize}
\usepackage{enumerate}
\usepackage{tablefootnote}
\usepackage{tabularx}
\usepackage{array}
\usepackage{diagbox}
\usepackage{geometry}
\usepackage{xcolor}
\definecolor{journalblue}{RGB}{26, 82, 118}   

\usepackage{graphicx}
\usepackage{subcaption}
\usepackage{booktabs}
\usepackage{caption}
\usepackage{float}
\usepackage{epstopdf} 
\usepackage{cite}
\usepackage{hyperref}
\hypersetup{
    colorlinks=true,
    linkcolor=journalblue,
    citecolor=journalblue,
    urlcolor=journalblue,
    bookmarksnumbered=true,
    bookmarksopen=true
}

\usepackage{xpatch}
\xapptocmd\normalsize{%
	\abovedisplayskip=12pt plus 3pt minus 6pt
	\abovedisplayshortskip=3pt plus 3pt
	\belowdisplayskip=12pt plus 3pt minus 6pt
	\belowdisplayshortskip=6pt plus 3pt minus 3pt
}{}{}

\numberwithin{equation}{section}
\allowdisplaybreaks

\newtheoremstyle{modernplain}%
  {12pt}
  {12pt}
  {\itshape}
  {}
  {\bfseries\color{journalblue}}
  {.}
  {.5em}
  {}

\newtheoremstyle{modernstyle}%
  {10pt}
  {10pt}
  {\normalfont}
  {}
  {\bfseries\color{journalblue}}
  {.}
  {.5em}
  {}

\theoremstyle{modernplain}
\newtheorem{theorem}{Theorem}[section]
\newtheorem{lemma}[theorem]{Lemma}

\newtheorem{corollary}[theorem]{Corollary}

\theoremstyle{modernstyle}

\begin{document}

\title[Logarithmic Coefficients]{Logarithmic coefficients associated with a subclass of starlike functions associated with left-half
of the lemniscate of Bernoulli}

\author{Ayush Kumar}
\address{Department of Mathematics, University of Delhi, New Delhi, India}
\email{akumar7@maths.du.ac.in}


\author{Naveen Kumar Jain}
\address{Aryabhatta College, University of Delhi, New Delhi, India}
\email{naveenjain@aryabhattacollege.ac.in}


\begin{abstract}
  Let $\mathcal{S}^*_{RL}$ denote the class of all analytic functions $f$ in the open unit disk with the normalizations $f(0) = f'(0) - 1 = 0$ such that $z f'(z)/f(z)$ lies in the interior of the left-half of the shifted lemniscate of Bernoulli $((x - \sqrt{2})^2 + y^2)^2 - 2((x - \sqrt{2})^2 - y^2) = 0$. In this paper, we estimate the logarithmic coefficients of this class $\mathcal{S}^*_{RL}$.
\end{abstract}

\maketitle

\section{Introduction and Preliminaries}

Let $\mathbb{D} := \{z \in \mathbb{C} : |z| < 1\}$ represent the open unit disk in the complex plane, and let $\mathcal{A}$ be the family of all analytic functions $f$ defined on $\mathbb{D}$ satisfying the standard normalization $f(0) = 0$ and $f'(0) = 1$. Thus, any function $f \in \mathcal{A}$ admits a power series representation of the form
\begin{equation}\label{eq1}
    f(z) = z + \sum_{n=2}^{\infty} a_n z^n, \quad z \in \mathbb{D};
\end{equation}
where the coefficients $a_n = a_n(f)$ depend on $f$.
We recall that an analytic function $w$ in $\mathbb{D}$ is called a Schwarz function if $w(0)=0$ and $|w(z)|<1$ for
$z\in\mathbb{D}$. If
\(
w(z)=b_1z+b_2z^2+\cdots,
\)
then, by the Schwarz lemma and the Schwarz--Pick lemma, we have
\(
|b_1|\leq 1
\text{ and }
|b_2|\leq 1-|b_1|^2.
\)

\begin{lemma}[Schwarz and Schwarz--Pick Lemmas]
Let $w$ be an analytic function in the open unit disk
$\mathbb{D}$ satisfying $w(0)=0$ and $|w(z)|<1$ for
all $z\in\mathbb{D}$. Then
\(
|w(z)|\leq |z|, z\in\mathbb{D},
\)
and
\[
|w'(z)|\leq
\frac{1-|w(z)|^2}{1-|z|^2},
\qquad z\in\mathbb{D}.
\]
Moreover, if
\(
w(z)=b_1z+b_2z^2+b_3z^3+\cdots,
\)
then
\(
|b_1|\leq 1, \
|b_2|\leq 1-|b_1|^2.
\)
\end{lemma}

The collection of all univalent (one-to-one) members in $\mathcal{A}$ is denoted by $\mathcal{S}$. Among the classical subfamilies of $\mathcal{S}$, the classes $\mathcal{S}^*(\alpha)$ and $\mathcal{C}(\alpha)$ are known as classes of starlike and convex functions of order $\alpha$, respectively.
Analytically, these geometric properties are characterized by well-known analytical conditions. Specifically, a function $f \in \mathcal{A}$ belongs to the class $\mathcal{S}^*(\alpha)$ if and only if
\begin{equation*}
    \text{Re} \left( \frac{z f'(z)}{f(z)} \right) > \alpha \quad (z \in \mathbb{D}),
\end{equation*}
and belongs to the class $\mathcal{C}$ if and only if
\begin{equation*}
    \text{Re} \left( 1 + \frac{z f''(z)}{f'(z)} \right) > \alpha \quad (z \in \mathbb{D}).
\end{equation*}
The above mentioned classes were introduced by Robertson. The classes $\mathcal{S}^* := \mathcal{S}^*(0)$ and $\mathcal{C} := \mathcal{C}(0)$ are the familiar classes of starlike and convex functions respectively. Goodman introduced the class $\mathcal{UCV}$ of uniformly convex functions $f \in \mathcal{A}$, which map every circular arc $\gamma$ contained in $\mathbb{D}$ with center $\zeta \in \mathbb{D}$ onto a convex arc. For $f \in \mathcal{A}$, R{\o}nning and Ma and Minda independently proved that
\[
f \in \mathcal{UCV} \Leftrightarrow \operatorname{Re}\left(\frac{zf''(z)}{f'(z)} + 1\right) > \left|\frac{zf''(z)}{f'(z)}\right| \quad (z \in \mathbb{D}).
\]
Thus, a function $f \in \mathcal{UCV}$ if $1 + zf''(z)/f'(z)$ lies in the domain bounded by the parabola $(\operatorname{Im} w)^2 = 2\operatorname{Re} w - 1$. Closely related to the class $\mathcal{UCV}$ is the class $\mathcal{S}_P$ of parabolic starlike functions, introduced by R{\o}nning [17] consisting of functions $f = zg'$ where $g \in \mathcal{UCV}$, that is, a function $f \in \mathcal{S}_P$ satisfies
\[
\left|\left(\frac{zf'(z)}{f(z)}\right)^2 - 1\right| < 1 \quad (z \in \mathbb{D}).
\]

The geometric characterization of starlike functions through the logarithmic derivative \(zf'(z)/f(z)\) provides a natural approach to constructing new subclasses by restricting its range to suitably chosen domains in the complex plane.

In this direction, Mendiratta, Nagpal and Ravichandran \cite{mendiratta2014} introduced a subclass of starlike functions associated with the left-half of a shifted Bernoulli lemniscate. The corresponding domain is obtained by translating the classical Bernoulli lemniscate through \(\sqrt{2}\) units along the real axis and considering its left-half lying in the right half-plane. More precisely, they considered the domain
\[
\Omega_{RL}=\left\{w\in\mathbb C:
\operatorname{Re}w>0,\
|(w-\sqrt{2})^2-1|<1
\right\}.
\]
Writing \(w=x+iy\), the boundary of this region is represented by
\[
\left((x-\sqrt{2})^2+y^2\right)^2
-2\left((x-\sqrt{2})^2-y^2\right)=0.
\]

Let \(\mathcal S_{RL}^{*}\) denote the class of functions \(f\in\mathcal A\) satisfying
\[
\frac{zf'(z)}{f(z)}\in\Omega_{RL},
\qquad z\in\mathbb D.
\]
Equivalently,
\[
\left|
\left(\frac{zf'(z)}{f(z)}-\sqrt{2}\right)^2-1
\right|<1,\qquad z\in\mathbb D,
\]
with
\[
\operatorname{Re}\left(\frac{zf'(z)}{f(z)}\right)>0.
\]
An important geometric inclusion established in [reference] is
\[
\Omega_{RL}\subset
\left\{w:\left|w-\frac12\right|<\frac12\right\}
\subset\{w:\operatorname{Re}w>0\}.
\]
Consequently, \(\mathcal S_{RL}^{*}\subset\mathcal S^{*}\), and every function in this class is starlike and hence univalent in \(\mathbb D\).

Furthermore, the class admits the following subordination characterization:
\[
\frac{zf'(z)}{f(z)}\prec\phi_0(z),
\]
where
\[
\phi_0(z)=\sqrt2-(\sqrt2-1)
\sqrt{\frac{1-z}{1+2(\sqrt2-1)z}}.
\]
The function \(\phi_0\) is univalent in \(\mathbb D\), satisfies \(\phi_0(0)=1\), and maps \(\mathbb D\) onto \(\Omega_{RL}\). This representation provides a useful analytical framework for investigating coefficient problems associated with the class.
\begin{center}
\begin{figure}[H]
  \includegraphics{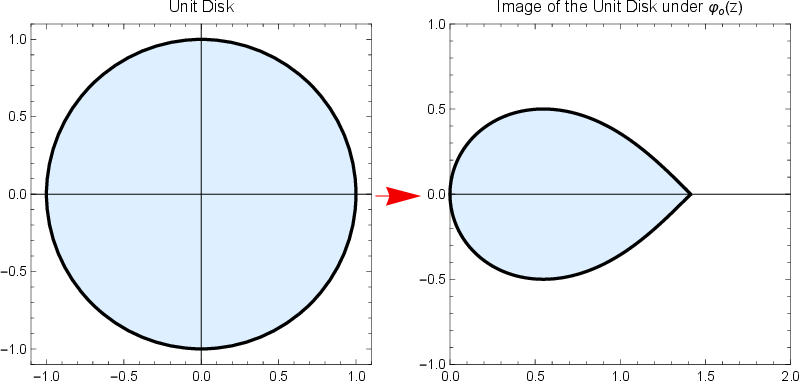}
  \caption{The image of unit disk $\mathbb{D}$ under $\phi_0(z)$ }
\end{figure}
\end{center}
\begin{lemma}[Mendiratta et al.~\cite{mendiratta2014}]\label{lem2a}
Let $f\in\mathcal{S}_{RL}^{*}$ be of the form
\[
f(z)=z+\sum_{n=2}^{\infty}a_nz^n.
\]
Then the following sharp coefficient estimates hold:
\[
|a_2|\leq\frac{5-3\sqrt{2}}{2},\qquad
|a_3|\leq\frac{5-3\sqrt{2}}{4},
\]
and
\[
|a_4|\leq\frac{5-3\sqrt{2}}{6}.
\]
These bounds are best possible.
\end{lemma}
\begin{lemma}[Libera--Z{\l}otkiewicz]\label{lem2}
Let
\[
p(z)=1+\sum_{n=1}^{\infty}c_nz^n
\]
be analytic in the unit disk $\mathbb{D}$ and satisfy
\(
Re(p(z))>0, z\in\mathbb{D}.
\)
Then there exist complex numbers $u$ and $v$ satisfying
\[
|u|\le1,\qquad |v|\le1,
\]
such that
\[
2c_2=c_1^2+u(4-c_1^2),
\]
and
\[
4c_3
=c_1^3
+2(4-c_1^2)c_1u
-c_1(4-c_1^2)u^2
+2(4-c_1^2)(1-|u|^2)v.
\]
\end{lemma}
%
The logarithmic coefficients $\gamma_n$ of a univalent function $f \in \mathcal{S}$ are defined by the naturally associated logarithmic lifting, given by the following series expansion:
\begin{equation}
    \log \left( \frac{f(z)}{z} \right) = 2 \sum_{n=1}^{\infty} \gamma_n z^n \quad (z \in \mathbb{D}).
\end{equation}
By differentiating both sides or equating the Taylor coefficients of the corresponding power series, the first few logarithmic coefficients can be expressed explicitly in terms of the standard coefficients $a_n$ of $f$ as follows:
\begin{equation}\label{eq7}
    \boxed{\gamma_1= \frac{1}{2} a_2,} \quad \boxed{\gamma_2 = \frac{1}{2} \left( a_3 - \frac{1}{2} a_2^2 \right),} \text{ and}  \quad \boxed{\gamma_3 = \frac{1}{2} \left( a_4 - a_2 a_3 + \frac{1}{3} a_2^3 \right).}\\
\end{equation}

\vspace{1cm}
\section{The Main Results}
\begin{theorem}\label{th11}
  Let \( f \in f \in \mathcal{S}^*_{RL} \) be of the form (\ref{eq1}). Then the logarithmic coefficients of the function $f$ satisfy the sharp bounds:
  \begin{enumerate}
    \item $|\gamma_1|\leq \frac{5-3\sqrt{2}}{4}$,
    \item $|\gamma_2|\leq \frac{5-3\sqrt{2}}{8}$,
    \item $|\gamma_3|\leq \frac{5-3\sqrt{2}}{12}$.
  \end{enumerate}
\end{theorem}

\begin{proof}

Since, $f \in \mathcal{S}^*_{RL}$ be given by \eqref{eq1}. We have
\[
\frac{z f'(z)}{f(z)}=\phi_0(w(z))
\]
where $$\phi_0(z)=\sqrt{2}-(\sqrt{2}-1)\sqrt{\dfrac{1-z}{1+2(\sqrt{2}-1)z}}=1+\sum_{n=1}^{\infty}B_nz^n $$ and $w$ is Schwarz function given as
\(
w(z) = b_1 z + b_2 z^2 + \cdots,
\)
then
\(
\phi_0(w(z)) = 1 + B_1 b_1 z + \cdots.
\)
Now comparing coefficients with
\[
\frac{z f'(z)}{f(z)} = 1 + a_2 z + \cdots,
\]
gives that
\(
a_2 = B_1 b_1,
\)
now by Schwarz lemma we get that
\(
|b_1| \leq 1,
\)
this gives
\[
|a_2| \leq B_1 = \frac{5 - 3\sqrt{2}}{2},
\]
hence, we obtain
\[
|\gamma_1|=\frac{|a_2|}{2}\leq \frac{5-3\sqrt{2}}{4}.
\]
The sharp function for this bound is $$  f_\theta (z)=z exp\left( \int_{0}^{z} \dfrac{\phi_0(t e^{\iota \theta})-1}{t}dt \right),\theta \in \mathbb{R} .$$
\medskip
Now for $\gamma_2(f)$,
we know that
\[
\gamma_2=\frac{1}{2}\left(a_3-\frac{a_2^2}{2}\right).
\]
Comparing the coefficients in
\[
\frac{zf'(z)}{f(z)}=\phi_0(w(z)),
\]
where $w(z)=b_1z+b_2z^2+\cdots$, we obtain
\(
a_2=B_1b_1
\)
and
\(
2a_3-a_2^2=B_1b_2+B_2b_1^2,
\)
where
\[
B_1=\frac{5-3\sqrt{2}}{2},
\qquad
B_2=\frac{71-51\sqrt{2}}{8}.
\]
Consequently,
\[
\gamma_2=\frac{1}{4}
\left(B_1b_2+B_2b_1^2\right).
\]
Since $w$ is a Schwarz function, the Schwarz--Pick lemma gives
\(
|b_2|\leq 1-|b_1|^2.
\)
Thus,
\begin{align*}
|\gamma_2|
&\leq \frac{1}{4}
\left(B_1|b_2|+|B_2||b_1|^2\right)\\
&\leq \frac{1}{4}
\left[B_1(1-|b_1|^2)+|B_2||b_1|^2\right]\\
&=\frac{1}{4}
\left[B_1-(B_1-|B_2|)|b_1|^2\right]\\
&\leq \frac{B_1}{4}
=\frac{5-3\sqrt{2}}{8},
\end{align*}
where we have used
\[
B_1-|B_2|=\frac{20-9\sqrt{2}}{8}>0.
\]

To establish the sharpness, consider the Schwarz function
$w(z)=z^2$. The corresponding function
\[
f(z)=z\exp\left(
\int_0^z\frac{\phi_0(t^2)-1}{t}\,dt
\right)
\]
belongs to $\mathcal{S}_{RL}^{*}$. For this function,
$b_1=0$ and $b_2=1$, and hence
\[
|\gamma_2|=\frac{B_1}{4}
=\frac{5-3\sqrt{2}}{8}.
\]
Therefore, the bound is sharp.

    For $\gamma_3(f)$:
    To find the sharp bound, we express $a_n$ in terms of the coefficients $c_n$ of a Caratheodory function $p \in \mathcal{P}$ (where $p(z)=1+\sum_{n=1}^{\infty}c_nz^n$ and $|c_n|\leq 2$). using the relation $zf'(z)=f(z)\phi_0((p(z)-1)/(p(z)+1))$, we obtain $a_2=1/4 (-1 + \sqrt{2}) (-c_1 + 2 \sqrt{2} c_1)$, $a_3=1/64 (-1 + \sqrt{2}) (-61 c_1^2 + 38 \sqrt{2} c_1^2 - 8 c_2 + 16 \sqrt{2} c_2)$ and $a_4=1/768 (-1 + \sqrt{2}) (-1197 c_1^3 + 875 \sqrt{2} c_1^3 - 840 c_1 c_2 +
   504 \sqrt{2} c_1 c_2 - 64 c_3 + 128 \sqrt{2} c_3)$. Substituting in expression of $\gamma_3$, we have
    \begin{equation}\label{eq8a}
\begin{aligned}
\gamma_3=\frac{1}{768}\left[
-5(-69+47\sqrt{2})c_1^3+24(17-13\sqrt{2})c_1c_2+32(5-3\sqrt{2})c_3
\right].
\end{aligned}
\end{equation}
    Next, using lemma \ref{lem2} with $c_1=c$ we get that
    \begin{equation*}\label{eq9}
    \begin{aligned}
      \gamma_3 &= \frac{1}{768} (16 c u (71 - 51 \sqrt{2} + 2 (-5 + 3 \sqrt{2}) u) + c^3 (589 - 415 \sqrt{2} + 4 (-71 + 51 \sqrt{2}) u\\
      &-8 (-5 + 3 \sqrt{2}) u^2) + 64 (5 - 3 \sqrt{2}) a v + 16 (-5 + 3 \sqrt{2}) a c^2 v)\\
               &= \frac{1}{768} (589 - 415 \sqrt{2}) c^3 + 1/192 (-71 + 51 \sqrt{2}) (-4 c + c^3) u\\
               &- \frac{1}{96} ((-5 + 3 \sqrt{2}) (-4 c + c^3)) u^2 + 1/48 (-5 + 3 \sqrt{2}) a (-4 + c^2)v
    \end{aligned}
    \end{equation*}
    where $a=(1-|u|^2)$.
    To find the maximum magnitude $|\gamma_3|$, we use the triangle inequality on $v$ and assume $|u|=x$
    \begin{equation*}
    \begin{aligned}
      |\gamma_3| \leq& \frac{ 589 - 415 \sqrt{2}}{768} c^3 + \frac{(-71 + 51 \sqrt{2}) (4 c - c^3)}{192}|u|\\
       &+ \frac{(5 - 3 \sqrt{2}) (4 c - c^3)}{96} |u|^2 + \frac{(5 - 3 \sqrt{2}) (1 - | u |^2) (4 - c^2)}{48}.
    \end{aligned}
    \end{equation*}
    We define the function $G(c,x)$ and analyse it's behaviour on region $[0,2]\times[0,1]$
    \begin{equation*}
    \begin{aligned}
      G(c,x)= &\frac{1}{768} (589 - 415 \sqrt{2}) c^3 + \frac{1}{192} (-71 + 51 \sqrt{2})(4  - c^2) c x\\
      &+ \frac{1}{96} (5 - 3 \sqrt{2}) (4  - c^2)c x^2 + \frac{1}{48} (5 - 3 \sqrt{2}) (1 - x^2) (4 - c^2).
    \end{aligned}
    \end{equation*}
    First, start with vertex points, by elementary calculation it can be easily deduced that
    \begin{align*}
    G(0,0)&=\frac{1}{12}(5-3\sqrt{2}),\, \qquad G(0,1)=0, \\ G(2,0)&=\frac{1}{96}(589-415\sqrt{2}),  \,G(2,1)=\frac{1}{96}(589-415\sqrt{2}).
    \end{align*}
Put
\[
A=\frac{589-415\sqrt{2}}{768},\quad
B=\frac{-71+51\sqrt{2}}{192},\quad
D=\frac{5-3\sqrt{2}}{96}.
\]
Then
\[
\begin{aligned}
G(c,x)={}&Ac^3+2D(4-c^2)
+Bc(4-c^2)x\\
&+D(4-c^2)(c-2)x^2.
\end{aligned}
\]

For  \(D>0\) and \(c\in[0,2]\), we have
\[
\frac{\partial^2G}{\partial x^2}
=2D(4-c^2)(c-2)\leq 0.\]
 Thus, \(G(c,x)\) is concave in \(x\) on
\([0,1]\).

It is easy to see that
\[
\frac{\partial G}{\partial x}=Bc+2D(c-2)x=0,
\]
if
\[
x=\frac{Bc}{2D(2-c)}
=\frac{(6\sqrt{2}-7)c}{4(2-c)}:=x_0(c).
\]

Also, for $c\leq {(8+16\sqrt{2})}/{21}\simeq 1.45845$,  \(x_0(c)\leq 1\).
Let $c_0={(8+16\sqrt{2})}/{21}$. Consequently,  for \(0\leq c\leq c_0\),  the maximum of \(G(c,x)\) with respect to \(x\)
is attained at \(x=x_0(c)\). Thus,
\begin{equation}\label{eq2}
G(c,x)\leq G(c,x_0(c)).
\end{equation}

For \(c_0\leq c\leq 2\), since \(x_0(c)\ge 1\)  and
\[
\frac{\partial G(c,x)}{\partial x}=2D(4-c^2)(c-2)\bigl(x-x_0(c)\bigr)\ge 0,
\]
for \(0\le x\le 1\), it follows that \(G(c,x)\) is nondecreasing on \([0,1]\). Hence,
\begin{equation}\label{eq5}
G(c, x)\leq G(c, 1).
\end{equation}

We now consider these two cases separately.\\
\textbf{Case 1.} \(0\leq c\leq c_0\). Define a function $F_1:[0, c_0]\rightarrow\mathbb{R}$ by
\[F_1(c)=G(x, x_0(c)).\]
Then
\begin{align*}
F_1(c)&=G\left(c,\frac{(6\sqrt{2}-7)c}{4(2-c)}\right)\\
&=\frac{1}{1536}\big[
(2287-1613\sqrt{2})c^3 +(2058-1470\sqrt{2})c^2 +640-384\sqrt{2}\big].
\end{align*}
Differentiating, we get
\[
F_1'(c)=\frac{c}{512}
\left[(2287-1613\sqrt{2})c
+1372-980\sqrt{2}\right].
\]
Since
\[
2287-1613\sqrt{2}>0
\]
and \(0\leq c<c_0\), it follows that
\[
\begin{aligned}
(2287-1613\sqrt{2})c+1372-980\sqrt{2}
&\leq c_0(2287-1613\sqrt{2})
+1372-980\sqrt{2}\\
&<2(2287-1613\sqrt{2})
+1372-980\sqrt{2}\\
&=5946-4206\sqrt{2}<0.
\end{aligned}
\]
Hence,
\[
F_1'(c)<0,\qquad 0<c\leq c_0.
\]
Therefore, \(F_1\) is decreasing on \([0,c_0]\). So,
\begin{equation}\label{eq3}
F_1(c)\leq F_1(0)
\end{equation}
By \eqref{eq2} and \eqref{eq3}, we have
\begin{equation}\label{eq4}
G(c,x)\leq G(c, x_0(c))\leq F_1(c)\leq F_1(0)=\frac{640-384\sqrt{2}}{1536}=\frac{5-3\sqrt{2}}{12}.
\end{equation}

\textbf{Case 2.} \(c_0< c\leq 2\). Define a function $F_2:(c_0, 2]\rightarrow\mathbb{R}$ by
\begin{equation}\label{eq6}
F_2(c)=G(c,1).
\end{equation}
Then
\[
F_2(c)=\frac{c}{768}
\left[(833-595\sqrt{2})c^2
+720\sqrt{2}-976\right].
\]
Differentiating the function $F_2$, we have
\[
F_2'(c)=\frac{1}{768}
\left[(2499-1785\sqrt{2})c^2
+720\sqrt{2}-976\right].
\]
Also, \[F_2''(c)=\frac{2499-1785\sqrt{2}c}{384}.
\]
Since $2499-1785\sqrt{2}<0$, the function \(F_2'(c)\) is decreasing for \(c>0\).
Moreover, at \(c=c_0\), direct calculation gives
\[
F_2'(c_0)=\frac{283-211\sqrt{2}}{1008}<0.
\]
It follows that
\[
F_2'(c)<0,\qquad c_0\leq c\leq 2.
\]
Hence, \(F_2\) is decreasing on \([c_0,2]\), and therefore
\(
F_2(c)\leq F_2(c_0).
\)
Since \(x_0(c_0)=1\), we have
\[
F_2(c_0)=G(c, c_0)=F_1(c_0)<F_1(0)
=\frac{5-3\sqrt{2}}{12}.
\]
Consequently,
\begin{equation}\label{eq7}
G(c,x)<\frac{5-3\sqrt{2}}{12} \qquad (c_0\leq c\leq 2).
\end{equation}

By  \eqref{eq4} and \eqref{eq7}, we conclude that
\[
G(c,x)\leq \frac{5-3\sqrt{2}}{12}\qquad (0\leq c\leq 2), (0\leq x\leq 1).
\]

Finally, equality is attained at \(c=0\) and \(x=0\), since
\[
G(0,0)=\frac{5-3\sqrt{2}}{12}.
\]
    For sharpness consider the function \[
    f(z)=z\exp\left(
    \int_0^z\frac{\phi_0(t^3)-1}{t}\,dt
    \right),
    \]  which gives $\gamma_3 = \textbf{(1/12)}(\textbf{5-3}\sqrt{\textbf{2}})$.
\end{proof}

\begin{theorem}\label{th5a}
Let $f\in\mathcal{S}_{RL}^{*}$ be of the form (\ref{eq1}). Then, for $\mu\in\mathbb{C}$, we have
\[
\left|a_3-\mu a_2^2\right|
\leq
\max\left\{
\frac{5-3\sqrt{2}}{4},
\frac{\left|157-111\sqrt{2}
-(172-120\sqrt{2})\mu\right|}{16}
\right\}.
\]
The inequality is sharp.
\end{theorem}

\begin{proof}
Since $f\in\mathcal{S}_{RL}^{*}$, by the definition of the class,
we have
\[
\frac{zf'(z)}{f(z)}\prec\phi_0(z),
\]
where
\[
\phi_0(z)=\sqrt{2}-(\sqrt{2}-1)
\sqrt{\frac{1-z}{1+2(\sqrt{2}-1)z}}.
\]
Thus, there exists a Schwarz function $w(z)=b_1z+b_2z^2+\cdots$
such that $\frac{zf'(z)}{f(z)}=\phi_0(w(z))$. Expanding
$\phi_0(z)$, we obtain
\[
\phi_0(z)=1+B_1z+B_2z^2+\cdots,
\]
where $B_1=\frac{5-3\sqrt{2}}{2}$ and
$B_2=\frac{71-51\sqrt{2}}{8}$.

On the other hand, for
$f(z)=z+a_2z^2+a_3z^3+\cdots$, we have
$\frac{zf'(z)}{f(z)}=1+a_2z+(2a_3-a_2^2)z^2+\cdots$.
Comparing the coefficients of $z$ and $z^2$ in
${zf'(z)}/{f(z)}=\phi_0(w(z))$, we get
\[
a_2=B_1b_1,\qquad
2a_3-a_2^2=B_1b_2+B_2b_1^2.
\]
Consequently,
\[
a_3=\frac{B_1}{2}b_2+
\frac{B_1^2+B_2}{2}b_1^2.
\]
Therefore,
\[
a_3-\mu a_2^2
=\frac{B_1}{2}b_2+
\frac{1}{2}\left[B_2+(1-2\mu)B_1^2\right]b_1^2.
\]
Since $w$ is a Schwarz function so $|b_1|\leq 1$ and the Schwarz--Pick lemma gives
$|b_2|\leq 1-|b_1|^2$. Hence, using the triangle inequality, we
obtain
\begin{align*}
|a_3-\mu a_2^2|
&\leq \frac{B_1}{2}|b_2|
+\frac{1}{2}\left|B_2+(1-2\mu)B_1^2\right||b_1|^2\\
&\leq \frac{B_1}{2}(1-|b_1|^2)
+\frac{1}{2}\left|B_2+(1-2\mu)B_1^2\right||b_1|^2\\
&\leq \max\left\{
\frac{B_1}{2},
\frac{1}{2}\left|B_2+(1-2\mu)B_1^2\right|
\right\}.
\end{align*}
Substituting the values of $B_1$ and $B_2$, we have
$\frac{B_1}{2}=\frac{5-3\sqrt{2}}{4}$ and
\[
\frac{1}{2}\left[B_2+(1-2\mu)B_1^2\right]
=\frac{157-111\sqrt{2}-(172-120\sqrt{2})\mu}{16}.
\]
Thus,
\[
|a_3-\mu a_2^2|
\leq
\max\left\{
\frac{5-3\sqrt{2}}{4},
\frac{|157-111\sqrt{2}-(172-120\sqrt{2})\mu|}{16}
\right\}.
\]

To establish the sharpness of the inequality, we consider the
following two cases.

\noindent\textbf{Case 1.}
Suppose that
\[
\frac{5-3\sqrt{2}}{4}
\geq
\frac{|157-111\sqrt{2}-(172-120\sqrt{2})\mu|}{16}.
\]
Choose the Schwarz function $w(z)=z^2$. The corresponding
function is
\[
f_1(z)=z\exp\left(
\int_0^z\frac{\phi_0(t^2)-1}{t}\,dt
\right).
\]
Clearly, $f_1\in\mathcal{S}_{RL}^{*}$, since
$\frac{zf_1'(z)}{f_1(z)}=\phi_0(z^2)$. In this case,
$b_1=0$ and $b_2=1$. Therefore, $a_2=0$ and
$a_3=\frac{B_1}{2}$, which gives
\[
|a_3-\mu a_2^2|
=\frac{B_1}{2}
=\frac{5-3\sqrt{2}}{4}.
\]
Hence, equality is attained in the first case.

\noindent\textbf{Case 2.}
Suppose that
\[
\frac{5-3\sqrt{2}}{4}
\leq
\frac{|157-111\sqrt{2}-(172-120\sqrt{2})\mu|}{16}.
\]
Choose the Schwarz function $w(z)=z$. The corresponding
function is
\[
f_2(z)=z\exp\left(
\int_0^z\frac{\phi_0(t)-1}{t}\,dt
\right).
\]
Clearly, $f_2\in\mathcal{S}_{RL}^{*}$, since
$\frac{zf_2'(z)}{f_2(z)}=\phi_0(z)$. Here,
$b_1=1$ and $b_2=0$. Consequently,
$a_2=B_1$ and $a_3=\frac{B_1^2+B_2}{2}$.
It follows that
\[
\begin{aligned}
|a_3-\mu a_2^2|
&=\frac{1}{2}|B_2+(1-2\mu)B_1^2|\\
&=\frac{|157-111\sqrt{2}-(172-120\sqrt{2})\mu|}{16}.
\end{aligned}
\]
Thus, equality is also attained in the second case.
Therefore, the stated Fekete--Szeg\H{o} inequality is sharp.
\end{proof}
We can immediately deduce the following result of Hankel determinant as corollary from above theorem \ref{th5a}
\begin{corollary}
Let $f\in\mathcal{S}_{RL}^{*}$ be of the form
$f(z)=z+a_2z^2+a_3z^3+\cdots$. Then the second Hankel
determinant $H_2(1)=a_3-a_2^2$ satisfies
\[
|H_2(1)|=|a_3-a_2^2|
\leq \frac{5-3\sqrt{2}}{4}.
\]
The bound is sharp.
\end{corollary}

\begin{proof}
Since $f\in\mathcal{S}_{RL}^{*}$, there exists a Schwarz
function $w(z)=b_1z+b_2z^2+\cdots$ such that
\[
\frac{zf'(z)}{f(z)}=\phi_0(w(z)),
\]
where
\[
\phi_0(z)=1+B_1z+B_2z^2+\cdots,
\]
with
\[
B_1=\frac{5-3\sqrt{2}}{2},
\qquad
B_2=\frac{71-51\sqrt{2}}{8}.
\]
Comparing the coefficients of $z$ and $z^2$ on both sides
of the above subordination relation, we obtain
$a_2=B_1b_1$ and
$2a_3-a_2^2=B_1b_2+B_2b_1^2$. Hence,
\[
H_2(1)=a_3-a_2^2
=\frac{B_1}{2}b_2+\frac{B_2-B_1^2}{2}b_1^2.
\]
Since $w$ is a Schwarz function, the Schwarz--Pick lemma
gives $|b_1|\leq 1$ and
$|b_2|\leq 1-|b_1|^2$. Therefore,
\[
\begin{aligned}
|H_2(1)|
&\leq \frac{B_1}{2}|b_2|
+\frac{|B_2-B_1^2|}{2}|b_1|^2\\
&\leq \frac{B_1}{2}(1-|b_1|^2)
+\frac{|B_2-B_1^2|}{2}|b_1|^2.
\end{aligned}
\]
A direct calculation gives
\[
B_2-B_1^2
=\frac{-29+21\sqrt{2}}{8}>0.
\]
Moreover,
\[
B_1-(B_2-B_1^2)
=\frac{49-33\sqrt{2}}{8}>0.
\]
Thus, $B_2-B_1^2<B_1$, and consequently
\[
|H_2(1)|
\leq \frac{B_1}{2}
=\frac{5-3\sqrt{2}}{4}.
\]

To show that this bound is sharp, consider the Schwarz
function $w(z)=z^2$. The corresponding function is given by
\[
f_2(z)=z\exp\left(
\int_0^z\frac{\phi_0(t^2)-1}{t}\,dt
\right).
\]
Clearly, $zf_2'(z)/f_2(z)=\phi_0(z^2)$, so
$f_2\in\mathcal{S}_{RL}^{*}$. Comparing coefficients in
this relation gives $a_2=0$ and $a_3=B_1/2$. Hence,
\[
|H_2(1)|
=|a_3-a_2^2|
=\frac{B_1}{2}
=\frac{5-3\sqrt{2}}{4}.
\]
Therefore, the stated bound is sharp.
\end{proof}
As an application of the sharp estimate for the second Hankel determinant obtained above, we now establish a sharp bound for a combination of the first two logarithmic coefficients.
\begin{corollary}
Let $f\in\mathcal{S}_{RL}^{*}$ and let $\gamma_n$ denote
its logarithmic coefficients defined by
\[
\log\frac{f(z)}{z}=2\sum_{n=1}^{\infty}\gamma_nz^n.
\]
Then
\[
\left|\gamma_2-\gamma_1^2\right|
\leq \frac{5-3\sqrt{2}}{8}.
\]
The bound is sharp.
\end{corollary}

\begin{proof}
From the relations between the logarithmic coefficients
and the coefficients of $f$, we have
$\gamma_1=\frac{a_2}{2}$ and
$\gamma_2=\frac12(a_3-\frac12a_2^2)$. Hence,
\[
\gamma_2-\gamma_1^2
=\frac12(a_3-a_2^2).
\]
Using the sharp estimate for the second Hankel determinant
$H_2(1)=a_3-a_2^2$, we obtain
\[
\left|\gamma_2-\gamma_1^2\right|
=\frac12|a_3-a_2^2|
\leq\frac{5-3\sqrt{2}}{8}.
\]

To show that the bound is sharp, consider the Schwarz
function $w(z)=z^2$ and the corresponding function
\[
f_2(z)=z\exp\left(
\int_0^z\frac{\phi_0(t^2)-1}{t}\,dt
\right).
\]
For this function, $a_2=0$ and
$a_3=B_1/2=(5-3\sqrt{2})/4$. Thus,
\[
\left|\gamma_2-\gamma_1^2\right|
=\frac12|a_3-a_2^2|
=\frac{5-3\sqrt{2}}{8}.
\]
Therefore, the bound is sharp.
\end{proof}

Since every function $f\in\mathcal{S}$ is univalent in
$\mathbb{D}$, its inverse function $F=f^{-1}$ exists and is
analytic in the image domain $f(\mathbb{D})$. By the
Koebe one-quarter theorem, the image domain $f(\mathbb{D})$
contains the disk $\{w\in\mathbb{C}:|w|<1/4\}$. Consequently,
the inverse function has a Taylor expansion
\[
F(w)=f^{-1}(w)
=w+\sum_{n=2}^{\infty}A_nw^n,
\qquad |w|<\frac14.
\]

The logarithmic coefficients of the inverse function are
defined by
\[
\log\frac{F(w)}{w}
=2\sum_{n=1}^{\infty}\Gamma_nw^n,
\qquad |w|<\frac14,
\]
where $\Gamma_n$ are called the inverse logarithmic
coefficients of $f$. The factor $2$ in the above definition
is consistent with the usual normalization of the
logarithmic coefficients of $f$, which are given by
\[
\log\frac{f(z)}{z}
=2\sum_{n=1}^{\infty}\gamma_nz^n.
\]

Thus, while $\gamma_n$ are determined by the logarithmic
expansion of $f(z)/z$, the inverse logarithmic coefficients
$\Gamma_n$ arise from the corresponding expansion of
$f^{-1}(w)/w$. Although both sequences are associated with
the same function, their coefficient expressions are
generally different.

To obtain the inverse logarithmic coefficients in terms
of the coefficients of $f$, we first express the
coefficients of its inverse function in terms of
$a_2,a_3,\ldots$. Let
\[
f(z)=z+a_2z^2+a_3z^3+a_4z^4+\cdots
\]
and
\[
F(w)=f^{-1}(w)
=w+A_2w^2+A_3w^3+A_4w^4+\cdots.
\]
Since $f(F(w))=w$, comparison of coefficients gives
\[
A_2=-a_2,\qquad
A_3=2a_2^2-a_3,\qquad
A_4=5a_2a_3-5a_2^3-a_4.
\]

On the other hand, using the expansion
\[
\log(1+\zeta)
=\zeta-\frac{\zeta^2}{2}
+\frac{\zeta^3}{3}-\cdots,
\]
we obtain
\begin{align*}
\log\frac{F(w)}{w}
={}&A_2w+
\left(A_3-\frac12A_2^2\right)w^2\\
&+\left(A_4-A_2A_3+\frac13A_2^3\right)w^3
+\cdots.
\end{align*}
Comparing the coefficients with the defining expansion of
the inverse logarithmic coefficients, we obtain
\[
\Gamma_1=\frac12A_2,\qquad
\Gamma_2=\frac12\left(A_3-\frac12A_2^2\right),
\]
and
\[
\Gamma_3=\frac12\left(A_4-A_2A_3+\frac13A_2^3\right).
\]
Substituting the expressions for $A_2,A_3$ and $A_4$ in
terms of the original coefficients, we arrive at
\[
\boxed{\Gamma_1=-\frac12a_2,}
\]
\[
\boxed{\Gamma_2=\frac12\left(\frac32a_2^2-a_3\right),}
\]
and
\[
\boxed{\Gamma_3
=\frac12\left(-a_4+4a_2a_3-\frac{10}{3}a_2^3\right).}
\]

The inverse logarithmic coefficients are also related to the ordinary logarithmic coefficients. In particular,
using the identities
$a_2=2\gamma_1$ and
$a_3=2\gamma_2+2\gamma_1^2$, we obtain
\[
\Gamma_1=-\gamma_1,\qquad
\Gamma_2=2\gamma_1^2-\gamma_2.
\]
Similarly, the third inverse logarithmic coefficient
satisfies
\[
\Gamma_3=-\gamma_3+6\gamma_1\gamma_2-6\gamma_1^3.
\]
These identities show that the inverse logarithmic coefficients involve nonlinear combinations of the ordinary logarithmic coefficients. Therefore, estimates for inverse logarithmic coefficients constitute a distinct coefficient problem and cannot, in general, be obtained directly from the corresponding estimates for ordinary logarithmic coefficients.

In view of these observations, it is natural to investigate the inverse logarithmic coefficients for various subclasses
of normalized univalent functions. Next, we consider the class $\mathcal{S}_{RL}^{*}$, and we know that $\mathcal{S}_{RL}^{*}\subset\mathcal{S}$, so the inverse
function of every member of this class is analytic in $|w|<1/4$. Now we obtain estimates for the first few inverse logarithmic coefficients associated with functions belonging to $\mathcal{S}_{RL}^{*}$.

\begin{theorem}
Let $f\in\mathcal{S}_{RL}^{*}$ be of the form (\ref{eq1}).
If the inverse function $F=f^{-1}$ is given by
\[
\log\frac{F(w)}{w}
=2\sum_{n=1}^{\infty}\Gamma_nw^n,
\]
then the first two inverse logarithmic coefficients satisfy
\[
|\Gamma_1|\leq\frac{5-3\sqrt{2}}{4}
\]
and
\[
|\Gamma_2|\leq\frac{101-69\sqrt{2}}{32}.
\]
Both bounds are sharp.
\end{theorem}

\begin{proof}
Since $f\in\mathcal{S}_{RL}^{*}$,
let
\[
F(w)=f^{-1}(w)=w+A_2w^2+A_3w^3+\cdots.
\]
Since $f(F(w))=w$, comparison of coefficients gives
$A_2=-a_2$ and $A_3=2a_2^2-a_3$.
Using the definition of inverse logarithmic coefficients,
\[
\log\frac{F(w)}{w}
=2\sum_{n=1}^{\infty}\Gamma_nw^n,
\]
and the expansion of $\log(1+\zeta)$, we obtain
\[
\Gamma_1=\frac12A_2=-\frac12a_2
\]
and
\[
\Gamma_2=\frac12\left(A_3-\frac12A_2^2\right)
=\frac12\left(\frac32a_2^2-a_3\right).
\]

Comparing the coefficients of $z$ and $z^2$ in $\frac{zf'(z)}{f(z)}=\phi_0(w(z))$, we get
\(
a_2=B_1b_1
\)
and
\(
2a_3-a_2^2=B_1b_2+B_2b_1^2.
\)
Consequently,
\[
a_3=\frac12\left[B_1b_2+(B_1^2+B_2)b_1^2\right].
\]

We first estimate $\Gamma_1$, since we know that $\Gamma_1=-\frac12a_2$,
we have
\[
|\Gamma_1|=\frac{B_1}{2}|b_1|.
\]
Since $w$ is a Schwarz function, the Schwarz lemma gives
$|b_1|\leq1$. Therefore,
\[
|\Gamma_1|\leq\frac{B_1}{2}
=\frac{5-3\sqrt{2}}{4}.
\]

To establish the sharpness of this bound, consider the
Schwarz function $w(z)=z$. The corresponding function is
\[
f_0(z)=z\exp\left(
\int_0^z\frac{\phi_0(t)-1}{t}\,dt
\right).
\]
Clearly, $f_0\in\mathcal{S}_{RL}^{*}$, since
$\frac{zf_0'(z)}{f_0(z)}=\phi_0(z)$. For this function,
$b_1=1$, and hence
\[
|\Gamma_1(f_0)|
=\frac{B_1}{2}
=\frac{5-3\sqrt{2}}{4}.
\]
Thus, the first bound is sharp.

Next, using the expression for $\Gamma_2$, we have
\begin{align*}
\Gamma_2
&=\frac12\left(\frac32a_2^2-a_3\right)
=\frac14\left[
(2B_1^2-B_2)b_1^2-B_1b_2
\right].
\end{align*}
Since $w$ is a Schwarz function, the Schwarz--Pick lemma
gives $|b_2|\leq1-|b_1|^2$. Hence, by the triangle inequality,
\begin{align*}
|\Gamma_2|
&\leq\frac14\left[
(2B_1^2-B_2)|b_1|^2+B_1|b_2|
\right]\\
&\leq\frac14\left[
(2B_1^2-B_2)|b_1|^2
+B_1(1-|b_1|^2)
\right]\\
&=\frac14\left[
B_1+(2B_1^2-B_1-B_2)|b_1|^2
\right].
\end{align*}
Now, a direct calculation gives
\[
2B_1^2-B_1-B_2
=\frac{81-57\sqrt{2}}{8}>0.
\]
Since $|b_1|\leq1$, we obtain
\[
\begin{aligned}
|\Gamma_2|
&\leq\frac14(2B_1^2-B_2)\\
&=\frac14\left[
2\left(\frac{5-3\sqrt{2}}{2}\right)^2
-\frac{71-51\sqrt{2}}{8}
\right]\\
&=\frac{101-69\sqrt{2}}{32}.
\end{aligned}
\]

To prove the sharpness of this estimate, we again consider
the Schwarz function $w(z)=z$. The corresponding function
is $f_0$, defined above, and belongs to
$\mathcal{S}_{RL}^{*}$. For this function, $b_1=1$ and
$b_2=0$. Therefore,
\[
\begin{aligned}
\Gamma_2(f_0)
&=\frac14(2B_1^2-B_2)\\
&=\frac{101-69\sqrt{2}}{32}.
\end{aligned}
\]
Consequently,
\[
|\Gamma_2(f_0)|
=\frac{101-69\sqrt{2}}{32}.
\]
Hence, the second bound is also sharp.
\end{proof}
\begin{theorem}
Let $f\in\mathcal{S}_{RL}^{*}$ be of the form (\ref{eq1}) and let $F=f^{-1}$ be defined by
\[
\log\frac{F(w)}{w}
=2\sum_{n=1}^{\infty}\Gamma_n w^n,
\qquad |w|<\frac14.
\]
Then the third inverse logarithmic coefficient satisfies
\[
|\Gamma_3|
\leq
\frac{1133}{64}-\frac{295\sqrt{2}}{24}.
\]
\end{theorem}
\begin{proof}
Since $f\in\mathcal{S}_{RL}^{*}$, we have
$\dfrac{zf'(z)}{f(z)}\prec\phi_0(z)$, where
\[
\phi_0(z)=\sqrt{2}-(\sqrt{2}-1)
\sqrt{\frac{1-z}{1+2(\sqrt{2}-1)z}}.
\]
Thus, there exists a Schwarz function $w(z)=b_1z+b_2z^2+b_3z^3+\cdots$ such that $\dfrac{zf'(z)}{f(z)}=\phi_0(w(z))$.
Expanding $\phi_0$, we obtain
$\phi_0(z)=1+B_1z+B_2z^2+B_3z^3+\cdots$, where
\[
B_1=\frac{5-3\sqrt{2}}{2},\qquad
B_2=\frac{71-51\sqrt{2}}{8},\qquad
B_3=\frac{589-415\sqrt{2}}{16}.
\]
On the other hand, for
$f(z)=z+a_2z^2+a_3z^3+a_4z^4+\cdots$, we have
\[
\frac{zf'(z)}{f(z)}
=1+a_2z+(2a_3-a_2^2)z^2
+(3a_4-3a_2a_3+a_2^3)z^3+\cdots.
\]
Comparing coefficients in
$\dfrac{zf'(z)}{f(z)}=\phi_0(w(z))$, we obtain
\(
a_2=B_1b_1, \
2a_3-a_2^2=B_1b_2+B_2b_1^2,
\)
 and
\(
3a_4-3a_2a_3+a_2^3
=B_1b_3+2B_2b_1b_2+B_3b_1^3.
\)
Consequently,
\[
a_3=\frac12\left[B_1b_2+(B_1^2+B_2)b_1^2\right]
\]
and
\[
a_4=\frac13\left[
B_1b_3+2B_2b_1b_2+B_3b_1^3
+3a_2a_3-a_2^3\right],
\]
now, from the inverse logarithmic coefficient relations, we have
\[
\Gamma_3=\frac12\left(
-a_4+4a_2a_3-\frac{10}{3}a_2^3
\right).
\]
Substituting the expressions for $a_2$, $a_3$ and $a_4$, and simplifying, we get
\[
\Gamma_3=
\frac{3\sqrt{2}-5}{12}b_3
+\frac{245-168\sqrt{2}}{48}b_1b_2
+\frac{1640\sqrt{2}-2339}{192}b_1^3.
\]
Since $w$ is a Schwarz function, we have $|b_1|\leq1$, $|b_2|\leq1$ and $|b_3|\leq1$. Applying the triangle inequality, it follows that
\[
\begin{aligned}
|\Gamma_3|
&\leq
\frac{5-3\sqrt{2}}{12}|b_3|
+\frac{245-168\sqrt{2}}{48}|b_1||b_2|\\
&\quad+
\frac{2339-1640\sqrt{2}}{192}|b_1|^3\\
&\leq
\frac{5-3\sqrt{2}}{12}
+\frac{245-168\sqrt{2}}{48}
+\frac{2339-1640\sqrt{2}}{192}\\
&=\frac{1133}{64}-\frac{295\sqrt{2}}{24}.
\end{aligned}
\]
This completes the proof.
\end{proof}
\begin{theorem}
Let $f\in\mathcal{S}_{RL}^{*}$ and let
\(
F(w)=f^{-1}(w)=w+A_2w^2+A_3w^3+\cdots
\)
be the inverse function of $f$. Then
\(
|A_2|\leq {(5-3\sqrt{2})}/{2}
\)
and
\(
|A_3|\leq {(187-129\sqrt{2})}/{16}.
\)
Both inequalities are sharp.
\end{theorem}

\begin{proof}
Let $f\in\mathcal{S}_{RL}^{*}$ be of the form
\[
f(z)=z+a_2z^2+a_3z^3+\cdots,
\]
and let its inverse function be given by
\(
F(w)=f^{-1}(w)=w+A_2w^2+A_3w^3+\cdots.
\)
By the well-known inverse coefficient relations, we have
\(
A_2=-a_2,\  A_3=2a_2^2-a_3.
\)
Since $f\in\mathcal{S}_{RL}^{*}$, there exists a Schwarz function
\(
\omega(z)=b_1z+b_2z^2+b_3z^3+\cdots
\)
such that
\(
{zf'(z)}/{f(z)}=\phi_0(\omega(z)),
\)
where
\(
\phi_0(z)=1+B_1z+B_2z^2+\cdots,
\)
with
\[
B_1=\frac{5-3\sqrt{2}}{2},
\qquad
B_2=\frac{71-51\sqrt{2}}{8}.
\]
On expanding both sides of the subordination relation and comparing the coefficients of $z$ and $z^2$, we obtain
\(
a_2=B_1b_1
\)
and
\(
2a_3-a_2^2=B_1b_2+B_2b_1^2.
\)\\
Consequently,
\[
a_3=\frac{1}{2}
\left[B_1b_2+(B_1^2+B_2)b_1^2\right].
\]
Using the relation $A_2=-a_2$, we get
\[
|A_2|=B_1|b_1|\leq B_1
=\frac{5-3\sqrt{2}}{2},
\]
where we have used the Schwarz lemma, $|b_1|\leq 1$.
Next, from $A_3=2a_2^2-a_3$, we obtain
\[
A_3=\frac{1}{2}
\left[(3B_1^2-B_2)b_1^2-B_1b_2\right].
\]
Substituting the values of $B_1$ and $B_2$, this becomes
\[
A_3=
\frac{187-129\sqrt{2}}{16}b_1^2
-\frac{5-3\sqrt{2}}{4}b_2.
\]
Now, by the Schwarz--Pick lemma, the coefficients of
$\omega$ satisfy
\(
|b_2|\leq 1-|b_1|^2.
\)
Therefore, putting $r=|b_1|$, where $0\leq r\leq 1$, we have
\[
\begin{aligned}
|A_3|
&\leq
\frac{187-129\sqrt{2}}{16}r^2
+\frac{5-3\sqrt{2}}{4}(1-r^2)\\
&=
\frac{5-3\sqrt{2}}{4}
+\frac{167-117\sqrt{2}}{16}r^2\\
&\leq
\frac{5-3\sqrt{2}}{4}
+\frac{167-117\sqrt{2}}{16}\\
&=\frac{187-129\sqrt{2}}{16},
\end{aligned}
\]
since $167-117\sqrt{2}>0$ and $r\leq 1$.

It remains to establish the sharpness of the above estimates.
Consider the function
\[
f_\theta(z)=z\exp\left(
\int_0^z\frac{\phi_0(e^{i\theta}t)-1}{t}\,dt
\right),
\qquad \theta\in\mathbb{R}.
\]
For this function,
\[
\frac{zf_\theta'(z)}{f_\theta(z)}
=\phi_0(e^{i\theta}z),
\]
so that $f_\theta\in\mathcal{S}_{RL}^{*}$.
The corresponding Schwarz function is
\(
\omega(z)=e^{i\theta}z,
\)
which gives $b_1=e^{i\theta}$ and $b_2=0$.
Consequently,
\[
|A_2|=B_1=\frac{5-3\sqrt{2}}{2}
\]
and
\[
|A_3|=\frac{3B_1^2-B_2}{2}
=\frac{187-129\sqrt{2}}{16}.
\]
Thus, both inequalities are sharp.
\end{proof}

\bibliographystyle{abbrv}
\bibliography{AKBibLog}
\end{document}